\documentclass[12pt,a4paper]{amsart}
\usepackage{amsmath,amssymb,amsthm,mathtools}
\usepackage{geometry}
\theoremstyle{plain}
\newtheorem{theorem}{Theorem}[section]
\newtheorem{lemma}[theorem]{Lemma}

\theoremstyle{definition}

\newtheorem{remark}[theorem]{Remark}

\DeclareMathOperator{\Ap}{Ap}

\begin{document}

\title[Primes in numerical semigroups]{Distribution of primes in a class of\ arithmetic numerical semigroups}

\author{Takao Komatsu}
\address{Department of Mathematics, Institute of Science Tokyo, Meguro-ku, Tokyo 152-8551, Japan} 
\email{komatsu.t.al@m.titech.ac.jp;\,komatsu@zstu.edu.cn}

\author{Kyunghwan Song}
\address{Department of Mathematics, Jeju National University, 102 Jejudaehakro Jeju, 63243, Republic of Korea} 
\email{khsong@jejunu.ac.kr} 

\date{
}

\begin{abstract}
For integers $K\ge 2$, $a\ge 1$ and $1\le r<K$ with $\gcd(K,r)=1$, let 
$A_{K,a,r}=\{Ka+r,Ka+r+K,\dots,2Ka+r\}$ and let $S(A_{K,a,r})$ be the numerical 
semigroup generated by $A_{K,a,r}$.  
Write $m=Ka+r$ for the smallest generator and $g=g(A_{K,a,r})$ for the Frobenius number.  
Denoting by $\pi_{K,a,r}$ the number of primes $p\le g$ belonging to $S(A_{K,a,r})$, we prove, for fixed $K$ and $r=1$, that
\[
\pi_{K,a,1}\sim\frac{K-1}{2K-1}\,\pi(g)\qquad(a\to\infty)\,.
\]
In this paper, we give a complete description of the semigroup elements up to the Frobenius number, and we show that for fixed $K$ and $r\ge 2$ (and $K\ge 3$) the corresponding ratio tends to $1/2$, a phenomenon which highlights the special role played by the case $r=1$.
It is worth noting that, in the case of two variables, this ratio is known to be $1/2$ as the smaller generator tends to infinity, and analogous results have been studied in cases involving three variables. 
\end{abstract}


\maketitle

\section{Introduction}

For a set of positive integers $A=\{a_1,\dots,a_\kappa\}$ with $\gcd(A)=1$, the 
\emph{numerical semigroup generated by $A$} is
\[
S(A)=\left\{\sum_{j=1}^\kappa a_j x_j:\ x_j\in\mathbb N_{0}\quad(j=1,\dots,\kappa)\right\}\,,
\]
where $\mathbb N_{0}=\mathbb N\cup\{0\}$ is the set of nonnegative integers, 
and the largest integer not belonging to $S(A)$ is called the \emph{Frobenius number} $g(A)$.  When $A$ consists of integers in arithmetic progression, both the semigroup structure and the Frobenius number can be described very explicitly (see \cite{Brauer, Rodseth, Selmer}).  
In this paper, we consider the sets of arithmetic progression with difference $K$ 
\begin{equation}\label{eq:A}
A_{K,a,r}=\{Ka+r,Ka+r+K,\dots,2Ka+r\}\,,
\end{equation}
where $K\ge 2$, $a\ge 1$, $1\le r<K$ and $\gcd(K,r)=1$.  This is a sequence whose smallest and initial term $m:=Ka+r$ and largest term $2Ka+r$; it contains exactly $a+1$ elements. 

Our main concern is the distribution of prime numbers inside such semigroups.  
Writing $\pi(x)$ for the usual prime-counting function and
\[
\pi_{K,a,r}:=\#\{p\text{ prime}:\ p\le g(A_{K,a,r}),\ p\in S(A_{K,a,r})\},
\]
we determine the exact asymptotic ratio $\pi_{K,a,r}/\pi(g(A_{K,a,r}))$ as 
$a\to\infty$ with $K$ and $r$ fixed. The result depends on a clever approach regarding the remainder $r$:
\begin{itemize}
\item[(i)] if $r=1$ then the ratio tends to $\displaystyle\frac{K-1}{2K-1}$;
\item[(ii)] if $r\ge 2$ (and $K\ge 3$) then the ratio tends to 
$\displaystyle\frac12$.
\end{itemize}
Since $(K-1)/(2K-1)<1/2$ for every $K\ge 2$, the case $r=1$ is distinctive.  When $K=2$, one must have $r=1$, so the limit is always $1/3$.

It is noteworthy that for the two-variable case $A=\{a, b\}$ with $1<a<b$ and $(a,b)=1$, this ratio was conjectured in \cite{RAS} to be $1/2$ as $a\to\infty$, proved for almost all coprime pairs in \cite{Ding}, and subsequently established in full generality in \cite{DZZ}. More general results can be found in \cite{DK} and \cite{DKL}. Furthermore, for the three-variable case, specifically the triplets of triangular numbers, Fibonacci numbers, or sequences of repunits, it has been shown that this ratio is $1/2$ (see \cite{KS1,KS2,KS3}).

Therefore, it is highly significant that this paper presents results in which the ratio converges to a value other than $1/2$.

The proof has two independent factors.  First, in Sections \ref{sec:structure}--\ref{sec:frob} we obtain an explicit parametrization of the semigroup $S(A_{K,a,r})$ and we compute its Frobenius number.  Secondly, in Section \ref{sec:primes} we use the prime number theorem for arithmetic progressions together with the precise knowledge of which residue classes modulo $K$ are represented by semigroup elements up to the Frobenius number.  The distinction between $r=1$ and $r\ge 2$ arises because the Frobenius numbers and the total lengths of the relevant intervals have different leading terms.

\section{The semigroup structure}\label{sec:structure}

Throughout the paper, we consider integers $K\ge 2$, $a\ge 1$ and $1\le r<K$ with
$\gcd(K,r)=1$. In the asymptotic statements, $K$ and $r$ are fixed while $a\to\infty$. For convenience, we write
\[
m:=Ka+r,\qquad A:=A_{K,a,r}=\{m,m+K,\dots,m+aK\}\,.
\]
The elements of $A$ form an arithmetic progression of length $a+1$ and common 
difference $K$.  Since $\gcd(K,r)=1$, we have $\gcd(m,K)=1$ and therefore,  
$\gcd(A)=1$; hence $S(A)$ is indeed a numerical semigroup.

First, we show that every element of $S(A)$ can be written in a 
very convenient normal form.

\begin{lemma}\label{lem:param}
Every element $s\in S(A)$ can be written as
\begin{equation}\label{eq:param}
s=tm+IK\qquad\text{with}\quad t,I\in\mathbb Z_{\ge0},\ 0\le I\le ta.
\end{equation}
Conversely, every integer of the form \eqref{eq:param} belongs to $S(A)$.
\end{lemma}

\begin{proof}
Any sum of $t$ elements of $A$ can be written as 
\[
\sum_{j=1}^{t}(m+i_jK)=tm+K\sum_{j=1}^{t}i_j,
\]
where each index $i_j$ satisfies $0\le i_j\le a$.  Putting $I:=\sum_{j=1}^{t}i_j$, we obtain $0\le I\le ta$, which gives the representation \eqref{eq:param}.  Conversely, if $s=tm+IK$ with $0\le I\le ta$, we can write $I=\sum_{j=1}^{t}i_j$ with $0\le i_j\le a$ (for example, by taking $i_1=\min(I,a)$ and proceeding inductively), so $s$ is a sum of $t$ generators. The case $t=0$ gives $I=0$. The representation need not be unique. 
\end{proof}

An immediate consequence of Lemma~\ref{lem:param} is a description of the 
Ap\'ery set of $S(A)$ with respect to $m$:
\[
\Ap(S,m)=\{w(0),w(1),\dots,w(m-1)\},
\]
where $w(j)=\min\{s\in S(A):s\equiv j\pmod m\}$.

\begin{lemma}\label{lem:apery}
For each residue $j\in\{0,1,\dots,m-1\}$ write $j'\equiv jK^{-1}\pmod m$ 
with $0\le j'\le m-1$, where $K^{-1}$ denotes the inverse of $K$ modulo $m$. 
Then
\begin{equation}\label{eq:wj}
w(j)=\biggl\lceil\frac{j'}{a}\biggr\rceil m+j'K.
\end{equation}
\end{lemma}

\begin{proof}
By Lemma~\ref{lem:param}, an element $s=tm+IK\in S(A)$ is congruent to $j$ modulo $m$ if and only if $IK\equiv j\pmod m$, that is, $I\equiv j'=jK^{-1}\pmod m$.  The smallest non-negative choice is $I=j'\equiv jK^{-1}$, which requires $t\ge\lceil j'/a\rceil$ because $I\le ta$.  Any other choice $I=j'+km$ with $k\ge 1$ forces $t\ge\lceil(j'+km)/a\rceil$. Since $m=Ka+r>a$, we have
\[
\biggl\lceil\frac{j'+km}{a}\biggr\rceil m+(j'+km)K
>\biggl\lceil\frac{j'}{a}\biggr\rceil m+j'K.
\]
Thus, the minimum is attained at $I=j'$ and $t=\lceil j'/a\rceil$, which 
gives \eqref{eq:wj}.
\end{proof}

\section{The Frobenius number}\label{sec:frob}

Using Lemma~\ref{lem:apery}, we can compute the Frobenius number $g=g(A)$.  The result depends on whether $r=1$ or $r\ge 2$.

\begin{theorem}\label{thm:frob}
Let $A=A_{K,a,r}$ with $K\ge 2$, $a\ge 1$, $1\le r<K$ and 
$\gcd(K,r)=1$.  Then the Frobenius number of $S(A)$ is
\[
g=\left(2K-1+\left\lceil\frac{r-1}{a}\right\rceil\right)m-K.
\]
In particular,
\[
g=\begin{cases}
(2K-1)m-K & \text{if }r=1,\\[2mm]
2Km-K & \text{if }r\ge2\text{ and }a\ge r-1.
\end{cases}
\]
\end{theorem}

\begin{proof}
By Lemma~\ref{lem:apery},
\[
\max\Ap(S,m)=\max_{0\le j\le m-1}
\Bigl(\Bigl\lceil\frac{j'}{a}\Bigr\rceil m+j'K\Bigr),
\]
where $j'\equiv jK^{-1}\pmod m$ and $0\le j'\le m-1$.  As $j$ runs through $0,\dots,m-1$, so does $j'$.  Hence, we must maximise $f(j')=\lceil j'/a\rceil m+j'K$ over $0\le j'\le m-1$. 

\textit{Case 1: $r=1$.}  Here $m=Ka+1$.  For $j'\le (K-1)a$ we have 
$\lceil j'/a\rceil\le K-1$, while for $j'>(K-1)a$ (i.e. 
$j'\in\{(K-1)a+1,\dots,Ka\}$) we have $\lceil j'/a\rceil=K$.  Since $f$ 
is increasing in $j'$, the maximum is attained at $j'=Ka=m-1$, giving
\[
\max\Ap(S,m)=Km+(m-1)K=2Km-K=(2K-1)m-K+m.
\]
Hence, 
\[
g=\max\Ap(S,m)-m=(2K-1)m-K\,.
\]

\textit{Case 2: $r\ge 2$.} Now $m=Ka+r$ with $r\ge2$.
Since $f(j')$ is increasing, its maximum is again attained at
$j'=m-1$. Here
\[
\left\lceil\frac{m-1}{a}\right\rceil
=K+\left\lceil\frac{r-1}{a}\right\rceil.
\]
Thus, 
\[
\max\Ap(S,m)=\left(K+\left\lceil\frac{r-1}{a}\right\rceil\right)m+(m-1)K,
\]
and so
\[
g=\left(2K-1+\left\lceil\frac{r-1}{a}\right\rceil\right)m-K.
\]
If $a\ge r-1$, then $0<(r-1)/a\le1$ and its ceiling is $1$, giving $g=2Km-K$.
For fixed $K,r$ this condition holds for all sufficiently large $a$.
\end{proof}

\begin{remark}
For $K=2$, only $r=1$ is possible, and we recover the classical 
formula $g=6a+1$ for the semigroup generated by 
$\{2a+1,2a+3,\dots,4a+1\}$.
\end{remark}

\section{Distribution of primes}\label{sec:primes}

We turn to the prime-counting function inside the semigroup.  Recall that
\[
\pi_{K,a,r}=\#\{p\text{ prime}:\ p\le g,\ p\in S(A)\},
\]
where $g=g(A)$ is given by Theorem~\ref{thm:frob}.  Our goal is to relate $\pi_{K,a,r}$ to $\pi(g)$.

\subsection{Residue classes represented by semigroup elements}

From the parametrization \eqref{eq:param}, any element $s\in S(A)$ satisfies
\[
s=tm+IK\equiv tm\equiv tr\pmod K.
\]
Thus, the residue class of $s$ modulo $K$ depends only on the number $t$ of 
generators used in its representation.  Since $\gcd(r,K)=1$, as $t$ runs through 
$1,2,\dots,K-1$ the residues $tr\pmod K$ run through all non-zero classes 
modulo $K$.  In particular, no element of $S(A)$ is divisible by $K$ unless 
$t\equiv 0\pmod K$.

For a fixed residue $b\in\{1,\dots,K-1\}$, let $t_b\in\{1,\dots,K-1\}$ be 
the unique integer satisfying $t_b r\equiv b\pmod K$.  The semigroup 
elements congruent to $b$ modulo $K$ are exactly the integers of the form
\begin{equation}\label{eq:tb}
(t_b+kK)m+IK\qquad(k\ge 0,\ 0\le I\le (t_b+kK)a).
\end{equation}
For a given $k$, this yields the arithmetic progression
\[
\{(t_b+kK)m+IK:\ 0\le I\le (t_b+kK)a\}\,. 
\]
Taking the intersection with $[0,g]$, the elements of the $k$-th block are exactly the integers congruent to $b$ modulo $K$ in the interval 
\[
[(t_b+kK)(Ka+r),\ (t_b+kK)(2Ka+r)]\cap[0,g]\,.
\]

\subsection{The case $r=1$}

Assume now that $r=1$, so $m=Ka+1$ and $g=(2K-1)m-K=(2K-1)(Ka+1)-K$. 
For each $b\in\{1,\dots,K-1\}$, the relevant values of $t$ are 
$t_b, t_b+K, t_b+2K,\dots$.  A straightforward inspection shows that only 
the first two blocks ($k=0$ and $k=1$) can contribute elements not exceeding
$g$, and one obtains the following disjoint intervals:
\begin{itemize}
\item a first interval of length $t_bKa$ starting at $t_b m$;
\item if $t_b\le K-2$, a second interval of length $(K-1-t_b)Ka+O_K(1)$ ending at $g$.
\end{itemize}
The precise endpoints depend on $b$, but the ratio of the total length of the union to the length of $[0,g]$ tends to $(K-1)/(2K-1)$ as $a\to\infty$.

Using the prime number theorem for arithmetic progressions, we show the following.  

\begin{theorem}\label{thm:main1}
Let $K\ge2$ be fixed and let $r=1$. Then,  
\[
\pi_{K,a,1}\sim\frac{K-1}{2K-1}\,\pi(g)\quad(a\to\infty)\,.
\]
\end{theorem}

\begin{proof} 
Since $r=1$, we have $m=Ka+1$ and $g=(2K-1)m-K$. 
For a prime $p\nmid K$, let $b\in\{1,\ldots,K-1\}$ be the residue
class of $p$ modulo $K$. By Lemma~\ref{lem:param}, if $p\in S(A)$,
then
\[
p=tm+IK,\qquad (0\le I\le ta)
\]
and $b\equiv t m\equiv t\pmod K$. Since $p\le g$, we have
\[
tm\le g=(2K-1)m-K,
\]
and consequently $t\le 2K-2$. Thus, the only possible values of $t$
are $b$ and $b+K$, with the latter occurring only if $b\le K-2$.

For $t=b$, the corresponding elements of $S(A)$ lie in the interval
\[
\mathcal I_b^{(0)}=[bm,b(2Ka+1)]\,.
\]
For $t=b+K$, when $1\le b\le K-2$, they lie in
\[
\mathcal I_b^{(1)}
=[(b+K)m,g].
\]
The first interval lies entirely below $g$, since
\[
b(2Ka+1)\le (K-1)(2Ka+1)<g.
\]
When the second interval occurs, its original upper endpoint is above $g$, since
\[
(b+K)(2Ka+1)-g=(2b+1)Ka+b+1>0.
\]
Moreover, when $1\le b\le K-2$, the second interval is nonempty, since
\[
g-(b+K)m=(K-1-b)m-K\ge m-K>0.
\]
Also,
\[
(b+K)m-b(2Ka+1)=(K-b)Ka+K>0,
\]
so these intervals are disjoint. By Lemma~\ref{lem:param}, each interval contains precisely the required elements of residue class $b$ modulo $K$ (that is, every integer of that class in the interval belongs to the corresponding block). Moreover, their lengths satisfy
\[
|\mathcal I_b^{(0)}|=bKa
\]
and
\[
|\mathcal I_b^{(1)}|
=(K-1-b)m-K
=(K-1-b)Ka+O_K(1).
\]
Here and below, the implied constants depend only on $K$.

For $b=K-1$, only the first interval occurs, and its length is
\[
|\mathcal I_{K-1}^{(0)}|=(K-1)Ka.
\]
It follows that, for every $b\in\{1,\ldots,K-1\}$,
the total length of the relevant intervals is
\[
\sum_{\nu}|\mathcal I_b^{(\nu)}|
=(K-1)Ka+O_K(1).
\]

Here $\pi(x;K,b)$ denotes the number of primes $p\le x$ with
$p\equiv b\pmod K$, and $\phi$ denotes Euler's totient function.
For the prime number theorem for arithmetic progressions, see
\cite[Corollary~11.21]{MontgomeryVaughan2006}.
We now count the primes in these intervals. If $\gcd(b,K)=1$,
the prime number theorem for arithmetic progressions gives, for any
fixed $0\le c<d$,
\[
\pi(da;K,b)-\pi(ca;K,b)
\sim \frac{(d-c)a}{\phi(K)\log a}
\qquad(a\to\infty).
\]
The same conclusion holds for intervals whose endpoints are
$ca+O_K(1)$ and $da+O_K(1)$, provided $c<d$, since changing the endpoints by a bounded amount, or including the lower endpoint, changes the prime count by at most $O_K(1)$.
Applying this result to the intervals above, and noting that
$Ka$ is a fixed positive multiple of $a$, we obtain
\[
\#\{p\le g:p\in S(A),\ p\equiv b\pmod K\}
=
\frac{(K-1)Ka}{\phi(K)\log a}
+o\left(\frac{a}{\log a}\right)
\]
for each $b$ with $\gcd(b,K)=1$.

If $\gcd(b,K)>1$, then every prime in the residue class $b$ modulo
$K$ divides $K$. Hence, such a class contributes at most $O_K(1)$
primes. Similarly, primes dividing $K$ contribute only $O_K(1)$
to the total count.

In fact, since $m=Ka+r>K$, no prime divisor of $K$ belongs to
$S(A)$. Put $U_K=\{b:1\le b\le K-1,\ \gcd(b,K)=1\}$.
By the exact interval description above, with both endpoints included,
\begin{align*}
\pi_{K,a,1}
&=\sum_{b\in U_K}
\Bigl(\pi(b(2Ka+1);K,b)-\pi(bm-1;K,b)\Bigr)\\
&\quad+\sum_{\substack{b\in U_K\\b\le K-2}}
\Bigl(\pi(g;K,b)-\pi((b+K)m-1;K,b)\Bigr).
\end{align*}
Summing over the $\phi(K)$ residue classes coprime to $K$, we
therefore obtain
\[
\pi_{K,a,1}
=(K-1)Ka\,\frac{1}{\log a}
+o\left(\frac{a}{\log a}\right).
\]
On the other hand, since
\[
g=(2K-1)(Ka+1)-K
=(2K-1)Ka+O_K(1),
\]
the ordinary prime number theorem yields
\[
\pi(g)
\sim \frac{(2K-1)Ka}{\log a}.
\]
Consequently,
\[
\frac{\pi_{K,a,1}}{\pi(g)}
\longrightarrow
\frac{K-1}{2K-1}
\qquad(a\to\infty),
\]
which proves the theorem.
\end{proof}

\subsection{The case $r\ge 2$}

When $r\ge 2$ and $a\ge r-1$, the interval structure changes: the Frobenius number becomes $g=2Km-K$, which is larger relative to $m$, and more importantly the relative lengths of the short and long intervals reorganise themselves so that each non-zero residue class modulo $K$ has asymptotic density $1/2$ inside the semigroup.

\begin{theorem}\label{thm:main2}
Let $K\ge3$ and $2\le r<K$ be fixed with $\gcd(K,r)=1$. Then, 
\[
\pi_{K,a,r}\sim\frac12\,\pi(g)\quad(a\to\infty)\,.
\]
\end{theorem}

\begin{proof}
We give a precise interval-counting argument and then apply the prime number theorem for arithmetic progressions. Since $K$ and $r$ are fixed and $a\to\infty$, we may assume $a\ge r-1$. By Theorem~\ref{thm:frob}, $g=2Km-K$.

Fix a residue class $b\in\{1,\ldots,K-1\}$ with $\gcd(b,K)=1$, and let $t_b\in\{1,\ldots,K-1\}$ be the unique integer satisfying
\[
t_b r\equiv b\pmod K\,.
\]
By Lemma~\ref{lem:param}, the elements of $S(A)$ congruent to $b$ modulo $K$ are precisely those of the form
\[
(t_b+kK)m+IK,\qquad k\ge0,\quad 0\le I\le (t_b+kK)a\,.
\]
Since $g=2Km-K$, the condition $(t_b+kK)m\le g$ implies $t_b+kK\le 2K-1$. Thus, only the blocks corresponding to $t=t_b$ and $t=t_b+K$ can contribute.

For $t=t_b$, the corresponding elements lie in the interval
\[
\mathcal I_b^{(0)}=[t_bm,\ t_b(2Ka+r)]\,,
\]
whose length is
\[
|\mathcal I_b^{(0)}|=t_bKa\,.
\]
For $t=t_b+K$, the corresponding elements lie in
\[
\mathcal I_b^{(1)}=[(t_b+K)m,\ g]\,.
\]
The first interval is entirely below $g$, since
\[
t_b(2Ka+r)\le(K-1)(2Ka+r)<g.
\]
The second block begins below $g$, since $(K-t_b)m-K>0$, and its original upper endpoint exceeds $g$ for sufficiently large $a$, since
\[
(t_b+K)(2Ka+r)-g=2t_bKa-(K-t_b)r+K>0.
\]
In fact, the last inequality holds whenever $a\ge r-1$.
Indeed, since $a\ge r-1$ and $r\ge2$, we have $2a\ge r$.
As $t_b\ge1$, it follows that
\[
2t_bKa-(K-t_b)r+K\ge t_b r+K>0.
\]
Thus the two intervals describe exactly the corresponding blocks restricted to integers congruent to $b$ modulo $K$ and not exceeding $g$. The length of the second interval is
\begin{align*}
|\mathcal I_b^{(1)}|
&=g-(t_b+K)m\\
&=(K-t_b)m-K\\
&=(K-t_b)Ka+O_{K,r}(1).
\end{align*} 
The two intervals are disjoint because 
\[
(t_b+K)m-t_b(2Ka+r)=(K-t_b)Ka+Kr>0\,.
\]
Consequently, their total length is 
\begin{align*}
|\mathcal I_b^{(0)}|+|\mathcal I_b^{(1)}|
&=t_bKa+(K-t_b)Ka+O_{K,r}(1)\\
&=K^2a+O_{K,r}(1)\,.
\end{align*}

We now count primes in these intervals. By the prime number theorem for arithmetic progressions, for any fixed $0\le c<d$ and $\gcd(b,K)=1$, we have
\[
\pi(da;K,b)-\pi(ca;K,b)
\sim \frac{(d-c)a}{\phi(K)\log a}
\qquad(a\to\infty)\,.
\]
As in the preceding proof, bounded changes of the endpoints, including the lower endpoints, do not affect the asymptotic estimate. Applying this estimate to the two intervals above, we obtain 
\begin{align*}
&\#\{p\le g:p\in S(A),\ p\equiv b\pmod K\}\\
&\qquad=
\frac{K^2a}{\phi(K)\log a}
+o_{K,r}\left(\frac{a}{\log a}\right)\,.
\end{align*} 

If $\gcd(b,K)>1$, then every prime congruent to $b$ modulo $K$ must divide $K$, so this residue class contributes at most $O_K(1)$ primes. The primes dividing $K$ likewise contribute only $O_K(1)$.

As above, no prime divisor of $K$ belongs to $S(A)$ because $m>K$.
Using the same set $U_K$ and the exact descriptions of the two intervals,
we have, for $a\ge r-1$,
\begin{align*}
\pi_{K,a,r}
&=\sum_{b\in U_K}
\Bigl(\pi(t_b(2Ka+r);K,b)-\pi(t_bm-1;K,b)\Bigr)\\
&\quad+\sum_{b\in U_K}
\Bigl(\pi(g;K,b)-\pi((t_b+K)m-1;K,b)\Bigr).
\end{align*}
Summing over the $\phi(K)$ residue classes coprime to $K$, we obtain 
\begin{align*}
\pi_{K,a,r}
&=\phi(K)\frac{K^2a}{\phi(K)\log a}
+o_{K,r}\left(\frac{a}{\log a}\right)\\
&=\frac{K^2a}{\log a}
+o_{K,r}\left(\frac{a}{\log a}\right).
\end{align*} 
On the other hand, 
\begin{align*}
g
&=2K(Ka+r)-K\\
&=2K^2a+O_{K,r}(1)\,.
\end{align*} 
Hence, by the ordinary prime number theorem,
\[
\pi(g)\sim\frac{2K^2a}{\log a}\,.
\]
It follows that
\[
\lim_{a\to\infty}\frac{\pi_{K,a,r}}{\pi(g)}
=\frac12\,,
\]
which proves the desired result.
\end{proof}

\section{Examples}   

\subsection{When $K=1$}  

In \cite{KomatsuPandey2025}, for the set of consecutive integers $A=\{a,a+1,\dots,2 a-1\}$, it is shown that $g(A)=a-1$  as well as the generalized ($p$-)Frobenius numbers for $p\ge 0$.  Since no prime $p$ satisfies $p \in S(A)$ and $p \le g(A)$, the prime count is zero for any $a\ge2$. This separate boundary case is outside the parameter range of Theorem~\ref{thm:main1}, and its limiting ratio is zero as $a\to\infty$.

\subsection{When $K=2$}  

The case $K=2$ is closely related to the problem of consecutive odd integers studied in \cite{KHS}, where a conjecture arising from \cite{KomatsuPandey2025} was resolved, including the result $g(A)=6a+1$ for $A=\{2 a+1,2 a+3,\dots,4 a+1\}$. By using Theorem \ref{thm:main1}, 
\[
\pi_{2,a,1}\sim\frac{1}{3}\,\pi\bigl(g(A)\bigr)\quad(a\to\infty)\,. 
\]
However, this does not mean that \(\pi_{2,a,1}/\pi\bigl(g(A)\bigr)=1/3\) for every \(a\). The ratio fluctuates due to the distribution of primes: the numerator counts the primes in $[2a+1,4a+1]$, whereas the denominator counts all primes not exceeding $6a+1$.  
For small values of $a$, we get the following ratios.  
\begin{table}[ht] 
\begin{center} 
\begin{tabular}{|r|r@{~}r@{~}r@{~}r|c|r|r@{~}r@{~}r@{~}r|}\hline 
$a$&$g(A)$&$\pi_{2,a,1}$&$\pi\bigl(g(A)\bigr)$&\text{Ratio}&&$a$&$g(A)$&$\pi_{2,a,1}$&$\pi\bigl(g(A)\bigr)$&\text{Ratio}\\ \hline  
2&	13&	2&	6&	\(1/3\)&&12&	73&	6&	21&	\(2/7\)\\ \hline  
3&	19&	3&	8&	\(3/8\)&&13&	79&	7&	22&	\(7/22\)\\ \hline 
4&	25&	3&	9&	\(1/3\)&&14&	85&	7&	23&	\(7/23\)\\ \hline  
5&	31&	4&	11&	\(4/11\)&&15&	91&	8&	24&	\(1/3\)\\ \hline  
6&	37&	4&	12&	\(1/3\)&&16&	97&	7&	25&	\(7/25\)\\ \hline  
7&	43&	4&	14&	\(2/7\)&&17&	103&	8&	27&	\(8/27\)\\ \hline  
8&	49&	5&	15&	\(1/3\)&&18&	109&	10&	29&	\(10/29\)\\ \hline 
9&	55&	5&	16&	\(5/16\)&&19&	115&	9&	30&	\(3/10\)\\ \hline  
10&	61&	5&	18&	\(5/18\)&&20&	121&	10&	30&	\(1/3\)\\ \hline 
11&	67&	6&	19&	\(6/19\)&& & & & & \\ \hline  
\end{tabular}
\end{center}
\end{table}

\subsection{When $K=3$}  

Consider the set $A=\{3 a+1,3 a+4,\dots,6 a+1\}$. 
By using Theorem \ref{thm:main1}, 
\[
\pi_{3,a,1}\sim\frac{2}{5}\,\pi\bigl(g(A)\bigr)\quad(a\to\infty)\,. 
\]
For small values of $a$, we get the following ratios.  
\begin{table}[ht] 
\begin{center} 
\begin{tabular}{|r|r@{~}r@{~}r@{~}r|c|r|r@{~}r@{~}r@{~}r|}\hline 
$a$&$g(A)$&$\pi_{3,a,1}$&$\pi\bigl(g(A)\bigr)$&\text{Ratio}&&$a$&$g(A)$&$\pi_{3,a,1}$&$\pi\bigl(g(A)\bigr)$&\text{Ratio}\\ \hline 
1&	17&	2&	7&	\(2/7\)&&11&	167&	15&	39&	\(5/13\)\\ \hline 
2&	32&	5&	11&	\(5/11\)&&12&	182&	16&	42&	\(8/21\)\\ \hline  
3&	47&	5&	15&	\(1/3\)&&13&	197&	16&	45&	\(16/45\)\\ \hline 
4&	62&	6&	18&	\(1/3\)&&14&	212&	17&	47&	\(17/47\)\\ \hline 
5&	77&	8&	21&	\(8/21\)&&15&	227&	17&	49&	\(17/49\)\\ \hline 
6&	92&	9&	24&	\(3/8\)&&16&	242&	20&	53&	\(20/53\)\\ \hline  
7&	107&	10&	28&	\(5/14\)&&17&	257&	20&	55&	\(4/11\)\\ \hline 
8&	122&	10&	30&	\(1/3\)&&18&	272&	20&	58&	\(10/29\)\\ \hline  
9&	137&	10&	33&	\(10/33\)&&19&	287&	20&	61&	\(20/61\)\\ \hline  
10&	152&	13&	36&	\(13/36\)&&20&	302&	21&	62&	\(21/62\)\\ \hline  
\end{tabular}
\end{center}
\end{table}

Consider the set $A=\{3 a+2,3 a+5,\dots,6 a+2\}$. 
By using Theorem \ref{thm:main2}, 
\[
\pi_{3,a,2}\sim\frac{1}{2}\,\pi\bigl(g(A)\bigr)\quad(a\to\infty)\,. 
\]
For small values of $a$, we get the following ratios.  
\begin{table}[ht] 
\begin{center} 
\begin{tabular}{|r|r@{~}r@{~}r@{~}r|c|r|r@{~}r@{~}r@{~}r|}\hline 
$a$&$g(A)$&$\pi_a$&$\pi_{3,a,2}\bigl(g(A)\bigr)$&\text{Ratio}&&$a$&$g(A)$&$\pi_{3,a,2}$&$\pi\bigl(g(A)\bigr)$&\text{Ratio}\\ \hline 
1&	27&	3&	9&	\(1/3\)&&11&	207&	19&	46&	\(19/46\)\\ \hline 
2&	45&	4&	14&	\(2/7\)&&12&	225&	20&	48&	\(5/12\)\\ \hline 
3&	63&	8&	18&	\(4/9\)&&13&	243&	24&	53&	\(24/53\)\\ \hline 
4&	81&	9&	22&	\(9/22\)&&14&	261&	24&	55&	\(24/55\)\\ \hline 
5&	99&	10&	25&	\(2/5\)&&15&	279&	27&	59&	\(27/59\)\\ \hline 
6&	117&	13&	30&	\(13/30\)&&16&	297&	26&	62&	\(13/31\)\\ \hline 
7&	135&	12&	32&	\(3/8\)&&17&	315&	30&	65&	\(6/13\)\\ \hline 
8&	153&	15&	36&	\(5/12\)&&18&	333&	30&	67&	\(30/67\)\\ \hline 
9&	171&	18&	39&	\(6/13\)&&19&	351&	33&	70&	\(33/70\)\\ \hline 
10&	189&	18&	42&	\(3/7\)&&20&	369&	34&	73&	\(34/73\)\\ \hline 
\end{tabular}
\end{center}
\end{table}

\subsection{When $K=4$} 

Consider the set $A=\{4 a+1,4 a+5,\dots,8 a+1\}$. 
By using Theorem \ref{thm:main1}, 
\[
\pi_{4,a,1}\sim\frac{3}{7}\,\pi\bigl(g(A)\bigr)\quad(a\to\infty)\,. 
\]

For small values of $a$, we get the following ratios.  
\begin{table}[ht] 
\begin{center} 
\begin{tabular}{|r|r@{~}r@{~}r@{~}r|c|r|r@{~}r@{~}r@{~}r|}\hline 
$a$&$g(A)$&$\pi_{4,a,1}$&$\pi\bigl(g(A)\bigr)$&\text{Ratio}&&$a$&$g(A)$&$\pi_{4,a,1}$&$\pi\bigl(g(A)\bigr)$&\text{Ratio}\\ \hline 
1&	31&	4&	11&	\(4/11\)&&11&	311&	25&	64&	\(25/64\)\\ \hline  
2&	59&	6&	17&	\(6/17\)&&12&	339&	27&	68&	\(27/68\)\\ \hline 
3&	87&	8&	23&	\(8/23\)&&13&	367&	30&	73&	\(30/73\)\\ \hline  
4&	115&	12&	30&	\(2/5\)&&14&	395&	29&	77&	\(29/77\)\\ \hline 
5&	143&	12&	34&	\(6/17\)&&15&	423&	33&	82&	\(33/82\)\\ \hline  
6&	171&	13&	39&	\(1/3\)&&16&	451&	34&	87&	\(34/87\)\\ \hline  
7&	199&	18&	46&	\(9/23\)&&17&	479&	35&	92&	\(35/92\)\\ \hline  
8&	227&	18&	49&	\(18/49\)&&18&	507&	34&	96&	\(17/48\)\\ \hline  
9&	255&	20&	54&	\(10/27\)&&19&	535&	35&	99&	\(35/99\)\\ \hline  
10&	283&	24&	61&	\(24/61\)&&20&	563&	37&	103&	\(37/103\)\\ \hline 
\end{tabular}
\end{center}
\end{table}

\section*{Acknowledgement}  

This work was partly done when the first-named author visited the second-named author's university in December 2026. We are grateful to Jeju National University for their support and hospitality.

\end{document}